\documentclass[11pt,reqno]{amsart}

\usepackage[T1]{fontenc}
\usepackage{lmodern}
\usepackage{amssymb}
\usepackage{microtype}
\usepackage[letterpaper,margin=1.1in]{geometry}
\usepackage{enumitem}
\usepackage{cite}
\usepackage[hidelinks]{hyperref}

\newtheorem{theorem}{Theorem}[section]
\newtheorem{lemma}[theorem]{Lemma}
\theoremstyle{remark}
\newtheorem{remark}[theorem]{Remark}
\newcommand{\R}{\mathcal R}
\newcommand{\D}{\mathcal D}
\newcommand{\E}{\mathcal E}
\newcommand{\Q}{\mathbb Q}

\title[Sharp constant for Garsia's interval matching]
{The sharp constant for Garsia's interval matching problem on grids}
\date{}
\author{Yu Pan}
\author{Tianyu Yuan}
\address{School of Mathematical Sciences, Eastern Institute of Technology, Ningbo, Zhejiang, 315200, China}
\email[Yu Pan]{AllisonPan97@outlook.com}
\email[Tianyu Yuan]{tyyuan@eitech.edu.cn}

\begin{document}

\begin{abstract}
    For integers $d,n\ge 1$, let $\sigma$ be an arbitrary ordering of the grid $[n]^d$. We prove that, for every real $M\ge 0$, the index intervals $[i,j]$ with $j-i\le (M/\sqrt d)^d$ admit an injection into distinct containing intervals whose endpoints represent grid points at Euclidean distance at most $M$. For each $d$, the sharp denominator in Garsia's formulation is $c_d=d^{d/2}$: no smaller value works for all $n$, $M$, and $\sigma$. An exact rank formula for families closed under taking subintervals turns generic rigidity into the inequalities of Hall's matching theorem. Two ways of adding a layer to a grid box give the required rigidity. Placing opposite corners first and last proves sharpness.
\end{abstract}
\maketitle

\section{Introduction and statement of the result}\label{sec:introduction}

Write $[n]=\{1,\ldots,n\}$, let $N=n^d$, and fix a bijection $\sigma:[N]\to[n]^d$. An index interval $[i,j]$ can be assigned to $[k,\ell]$ if $k\le i<j\le\ell$ and the grid points $\sigma(k),\sigma(\ell)$ are at Euclidean distance at most $M$. Different source intervals need different targets. How small can $c_d$ be if every interval with $j-i\le M^d/c_d$ must receive such a target for every integer \(n \ge 1\), every real \(M \ge 0\), and every ordering \(\sigma\)?

Garsia proved the gap bound $M$ in one dimension. For the grid $[n]^d$ he gave $3^d(d+3)^{d/2}$ as an admissible denominator for $M\le n^d$ and asked for the optimum~\cite[Theorems~1.1--1.2 and p.~618]{Garsia1978}. In the plane his estimate guarantees gaps up to $\lfloor M^2/45\rfloor$. Theorem~\ref{thm:main} gives $\lfloor M^2/2\rfloor$ for every side length and every ordering, and the denominator $2$ is sharp.

Let $\mathcal{E}_N=\{(i,j):1\le i<j\le N\}$ and identify $(i,j)$ with $[i,j]$.
For $s,M\ge0$, define
\begin{align*}
  \mathcal{R}_s &= \{(i,j)\in\mathcal{E}_N:j-i\le s\},\\
  \mathcal{D}_M(\sigma) &=
       \{(i,j)\in\mathcal{E}_N:\|\sigma(i)-\sigma(j)\|_2\le M\}.
\end{align*}
For $A,B\subseteq\mathcal{E}_N$, write $A\preceq B$ if there is an injection $f:A\to B$ such that $f(i,j)=(k,\ell)$ implies $k\le i<j\le\ell$. This is Garsia's interval order~\cite[pp.~616--617]{Garsia1978}. Since index gaps are integers, $\mathcal{R}_s=\mathcal{R}_{\lfloor s\rfloor}$.

\begin{theorem}\label{thm:main}
    For all integers $d,n\ge1$, all real $M\ge0$, and every ordering $\sigma$ of $[n]^d$,
    \begin{equation}\label{eq:main}
        \R_{(M/\sqrt d)^d}\preceq\D_M(\sigma).
    \end{equation}
    For each fixed $d$, the denominator $d^{d/2}$ is the least positive constant $c_d$ for which $\R_{M^d/c_d}\preceq\D_M(\sigma)$ holds for all $n$, $M$, and $\sigma$. It remains optimal when $M$ is restricted to positive integers with $M\le n^d$. In particular,
    \begin{equation*}
        c_d=d^{d/2}.
    \end{equation*}
\end{theorem}

Garsia~\cite[pp.~619--620]{Garsia1978} transferred the one-dimensional rearrangement inequality to the cube using a measure-preserving Peano curve of H\"older exponent $1/d$, as constructed by Milne~\cite{milne}. On a planar grid of side $n=2^k$, Niedermeier, Reinhardt and Sanders~\cite[Section~4]{mesh-indexings} construct an ordering $\tau$ with $\|\tau(u)-\tau(v)\|_2^2\le4|u-v|-2$ for $u\ne v$. Set $s=\lfloor(M^2+2)/4\rfloor$. Garsia's one-dimensional theorem applied to $\tau^{-1}\circ\sigma$ matches every source in $\mathcal{R}_s$ to a containing interval of $\tau$-index gap at most $s$, hence of squared grid distance at most $4s-2\le M^2$. This gives denominator $4$ on dyadic square grids. The lower bound for arbitrary orderings in~\cite[Section~5]{mesh-indexings} implies that any estimate $\|\tau(u)-\tau(v)\|_2^2\le K|u-v|$ uniform in $n$ requires $K\ge7/2$. The $7/2$ bound applies to a reference ordering $\tau$ that must control every pair in the grid. The matching that gives the planar denominator $2$ in Theorem~\ref{thm:main} may choose distinct containing targets from all of $\mathcal{D}_M(\sigma)$ for each $M$ and $\sigma$, regardless of their index gaps in $\tau$.

Garsia observed that interval matching is equivalent to the sum inequality for all nonnegative weights nondecreasing under containment~\cite[p.~618]{Garsia1978}. We verify Hall's condition in the full grid distance graph using the rank formula of Lemma~\ref{lem:ideal-rank}. For every ordering of a generically $t$-rigid graph, Theorem~\ref{thm:rigid-transport} matches $\mathcal{R}_t$ bijectively to any prescribed rigidity basis. The grid coordinates determine the available edges, and independent generic coordinates in dimension $t$ determine their rank. Section~\ref{sec:grid} constructs sufficiently rigid spanning graphs using grid edges of length at most $M$. Two related constructions are needed to cover each range $a\le M/\sqrt d<a+1$, where $a\ge1$ is an integer. Section~\ref{sec:sharp} combines the two constructions to prove existence, uses opposite corners to prove sharpness, and derives the weighted inequality.

\section{From generic rigidity to interval transport}\label{sec:rigidity}

We begin with a criterion for interval-containment matching in an arbitrary graph. It applies to every ordering of the graph's vertices.

Let $G$ be a graph on $[N]$, and let $t\ge1$ be an integer. For each vertex $i$, introduce a vector $p_i=(p_{i1},\ldots,p_{it})$, treating all its coordinates as algebraically independent variables over $\Q$. The generic $t$-dimensional rigidity matrix has one row for each edge $ij$. Its only nonzero blocks are $p_i-p_j$ at vertex $i$ and $p_j-p_i$ at vertex $j$. Write $r_t(G)$ for the rank over the rational-function field in these coordinates. Suppose $N\ge t+1$. For a vector $b$ and a skew-symmetric $t\times t$ matrix $A$ over the same field, set $u_i=b+Ap_i$. On the row corresponding to an edge $ij$, the matrix applied to $u$ gives
\begin{equation*}
    (p_i-p_j)^\top(u_i-u_j)
    =(p_i-p_j)^\top A(p_i-p_j)=0.
\end{equation*}
If every $u_i$ is zero, then $A(p_i-p_1)=0$ for every $i$. The generic points affinely span $t$-space, so $A=0$ and then $b=0$. These vectors therefore give a kernel subspace of dimension $t+\binom{t}{2}=\binom{t+1}{2}$. Hence the rank is at most
\begin{equation}\label{eq:max-rank}
    tN-\binom{t+1}{2}.
\end{equation}
We call $G$ \emph{generically $t$-rigid} if it has this rank. Our use of rigidity is entirely through this matrix-rank definition.

The next lemma shows that the bound in~\eqref{eq:max-rank} is attained by complete graphs and gives the extension step used later to build rigid graphs on the grid.

\begin{lemma}\label{lem:complete-extension}
    For the complete graph $K_s$, the generic rigidity rank is
    \begin{equation}\label{eq:complete-rank}
        r_t(K_s)=
        \begin{cases}
            \binom{s}{2},&0\le s\le t+1,\\[2pt]
            ts-\binom{t+1}{2},&s\ge t+1.
        \end{cases}
    \end{equation}
    If a generically $t$-rigid graph on at least $t+1$ vertices receives a new generic vertex joined to $t$ distinct old vertices, the enlarged graph is generically $t$-rigid.
\end{lemma}

\begin{proof}
    We begin with a rank-increment observation. Suppose a new vertex $v$ is joined to $r\le t$ distinct old vertices $i_1,\ldots,i_r$. In the $t$ columns belonging to $v$, the new rows contain the vectors
    \begin{equation*}  
        p_v-p_{i_1},\ldots,p_v-p_{i_r},
    \end{equation*}
    whereas every old row has zeros. These vectors are generically independent: setting $p_v=0$ and $p_{i_k}=e_k$ shows that one of their $r\times r$ minors is not the zero polynomial. Thus the new rows are independent modulo the old rows, and the rank increases by $r$.

    For $s\le t+1$, build $K_s$ one vertex at a time. The $j$th vertex has $j-1\le t$ predecessors, so the observation shows that the rank increases by $j-1$. Hence
    \begin{equation*}
        r_t(K_s)=\sum_{j=1}^{s}(j-1)=\binom{s}{2}.
    \end{equation*}

    Now suppose $s\ge t+1$. Applying~\eqref{eq:max-rank} with $N=s$ gives $r_t(K_s)\le ts-\binom{t+1}{2}$.
    Starting from $K_{t+1}$, select $t$ edges from each new vertex to distinct old vertices. By the rank-increment observation, these edges increase the rank by $t$ at every step. Thus
    \begin{equation*}
        r_t(K_s)\ge
        \binom{t+1}{2}+t(s-t-1)
        =ts-\binom{t+1}{2},
    \end{equation*}
    which proves the second line of~\eqref{eq:complete-rank}.

    Finally, suppose the old graph $G$ has $m\ge t+1$ vertices and is generically $t$-rigid. Joining a new vertex to $t$ distinct old vertices increases its rank from $tm-\binom{t+1}{2}$ by $t$. The resulting rank is $t(m+1)-\binom{t+1}{2}$, so the enlarged graph is generically $t$-rigid.
\end{proof}

An interval family $D\subseteq\E_N$ is \emph{downward closed} if, whenever $[i,j]\in D$, every subinterval $[k,l]\subseteq[i,j]$ with $k<l$ also belongs to $D$. We regard $D$ as a graph on $[N]$. The next identity explains why this interval order fits the rigidity matrix.

\begin{lemma}\label{lem:ideal-rank}
    For each $j\in[N]$, let $m_j$ be the number of neighbors of $j$ in $D$ that precede $j$. If $D$ is downward closed, then
    \begin{equation}\label{eq:ideal-rank}
        r_t(D)=\sum_{j=1}^N\min(t,m_j)=|D\cap\R_t|.
    \end{equation}
\end{lemma}

\begin{proof}
    Fix $j$. If $(i,j)\in D$ and $i<k<j$, then $(k,j)\in D$. Thus the earlier neighbors of $j$ form a terminal interval of $\{1,\ldots,j-1\}$. Every pair among these neighbors also lies in $D$, so they form a clique.
    
    Add the vertices in increasing order. At vertex $j$, choose $\min(t,m_j)$ of its incident edges to earlier neighbors. Their new-column blocks are generically independent. They increase the rank by at least $\min(t,m_j)$.
    
    For the reverse bound, let $C$ be the clique on the $m_j$ earlier neighbors, let $S$ be the set of all new incident edges, and let $D_{<j}$ be the graph induced by $1,\ldots,j-1$. Because $C\subseteq D_{<j}$, the row span of $C$ is contained in the row span of $D_{<j}$. The rows in $S$ can therefore add no more rank to $D_{<j}$ than they add to $C$. Hence
    \begin{equation*}
        r_t(D_{<j}\cup S)-r_t(D_{<j})
        \le r_t(C\cup S)-r_t(C).
    \end{equation*}
    The graph $C\cup S$ is $K_{m_j+1}$, so Lemma~\ref{lem:complete-extension} identifies the right side as
    \begin{equation*}
        r_t(K_{m_j+1})-r_t(K_{m_j})=\min(t,m_j).
    \end{equation*}
    This proves that the rank increment is exactly $\min(t,m_j)$. Summing over $j$ proves the first equality in~\eqref{eq:ideal-rank}.
    
    Finally, the earlier neighbors of $j$ are a terminal interval. Exactly $\min(t,m_j)$ of them satisfy $j-i\le t$; these are precisely the edges added at $j$ that belong to $\R_t$. Summing again gives the second equality.
\end{proof}

The rank identity converts rigidity into the full collection of Hall inequalities, not merely inequalities for individual source intervals.

\begin{theorem}\label{thm:rigid-transport}
    If $G$ is generically $t$-rigid on $N\ge t+1$ vertices, then every ordering of its vertices admits an injection \(f\colon \mathcal{R}_t \to E(G)\) such that \(I \subseteq f(I)\) for every \(I \in \mathcal{R}_t\).
\end{theorem}

\begin{proof}
    Fix an ordering and label the vertices $1,\ldots,N$. Choose a set $H\subseteq E(G)$ whose rigidity rows form a basis. By \eqref{eq:max-rank},
    \begin{equation*}
        |H|=tN-\binom{t+1}{2}=|\R_t|.
    \end{equation*}
    For any downward-closed interval family $D$, the rows of $H\cap D$ are independent. Lemma~\ref{lem:ideal-rank} therefore gives
    \begin{equation}\label{eq:downward-comparison}
        |H\cap D|\le r_t(D)=|\R_t\cap D|.
    \end{equation}
    An \emph{upward-closed} family $U$ contains every interval that contains one of its members. Its complement $D=\E_N\setminus U$ is downward closed. Since $|H|=|\R_t|$, subtracting \eqref{eq:downward-comparison} from these equal totals yields
    \begin{equation}\label{eq:upward-comparison}
        |H\cap U|\ge|\R_t\cap U|.
    \end{equation}
    
    For $S\subseteq\mathcal{R}_t$, let $\uparrow S$ consist of all intervals containing a member of $S$. Its intersection with $H$ is exactly the set of possible targets for $S$. Applying~\eqref{eq:upward-comparison} to this upward-closed family, we obtain
    \begin{equation*}
      |H\cap\uparrow S|
      \ge|\R_t\cap\uparrow S|
      \ge|S|.
    \end{equation*}
    These are Hall's conditions for the bipartite matching between $\R_t$ and $H$. Hall's theorem supplies an injection taking each source interval to a distinct containing interval in $H\subseteq E(G)$. The chosen ordering was arbitrary.
\end{proof}

\begin{remark}
    For $t=1$, generic $1$-rigidity is connectivity. Theorem~\ref{thm:rigid-transport} then says that, in every ordering of a connected graph, the adjacent index pairs can be matched to distinct containing graph edges.

    For a planar example, triangulate a convex polygon with vertices $v_1,\ldots,v_N$ in boundary order by drawing the diagonals from $v_1$. Start with the triangle $v_1v_2v_3$. Each later vertex $v_j$ is joined to $v_1$ and $v_{j-1}$, so Lemma~\ref{lem:complete-extension} gives generic $2$-rigidity. The $N$ sides and $N-3$ diagonals give exactly $2N-3$ edges, so the entire edge set is a rigidity basis. In every ordering of the vertices, the gap-one and gap-two intervals therefore match bijectively to the edges of the fan, each edge spanning its assigned interval.
\end{remark}

\begin{remark}[Why principal Hall tests do not suffice]
    Theorem~\ref{thm:rigid-transport} controls every upward-closed interval family. Checking only principal upward families and the total number of edges would not give a valid general matching criterion. Here is a six-vertex example.
    
    On the ordered vertices $\{0,1,2,3,4,5\}$, let $t=2$. The source edges and nine target edges are
    \[
      \begin{aligned}
        \R_2&=\{01,02,12,13,23,24,34,35,45\},\\
        H&=\{01,05,12,13,14,15,23,24,34\}.
      \end{aligned}
    \]
    Using the displayed source-edge order, the principal upper-set cardinalities in $\R_2$ and $H$ are
    \[
      \begin{aligned}
        (|\R_2\cap\uparrow e|)_{e\in\R_2}&=(2,1,3,1,3,1,3,1,2),\\
        (|H\cap\uparrow e|)_{e\in\R_2}&=(2,1,5,4,6,4,5,2,2).
      \end{aligned}
    \]
    Thus all principal inequalities hold, and $|H|=|\R_2|=9$. Nevertheless, the upward-closed family of intervals with first endpoint $0$ or last endpoint $5$ contains the four source pairs $01,02,35,45$ but only the three target pairs $01,05,15$. Hall's inequality fails for this family. This is an abstract graph example, not a grid-distance graph.
\end{remark}

\section{Rigid graphs from grid neighborhoods}\label{sec:grid}

Let $G_M$ be the graph on $[n]^d$ in which two grid points are adjacent when their Euclidean distance is at most $M$. To apply Theorem~\ref{thm:rigid-transport}, we need enough generic rigidity in this \emph{abstract} graph. We obtain it by growing rectangular boxes one coordinate layer at a time.

\begin{lemma}\label{lem:rho-box}
    For an integer $a$ with $1\le a<n$, set
    \begin{equation*}
        \rho_a=\sqrt{a^2+(d-1)(a-1)^2}.
    \end{equation*}
    Geometrically, $\rho_a$ is the greatest distance from $(a+1,1,\ldots,1)$ to a point of the box $[a]^d$. If $M\ge\rho_a$, then $G_M$ is generically $a^d$-rigid.
\end{lemma}

\begin{proof}
    Put $t=a^d$. The $t$ points of $[a]^d$ form a clique, since their pairwise distances are at most $\sqrt d\,(a-1)\le\rho_a$. The point
    \begin{equation*}
      q=(a+1,1,\ldots,1)
    \end{equation*}
    is adjacent to all of them: its coordinate differences from a point of $[a]^d$ are at most $a$ in the first coordinate and $a-1$ in every other coordinate. Hence $[a]^d\cup\{q\}$ induces $K_{t+1}$ and is generically $t$-rigid by Lemma~\ref{lem:complete-extension}.
    
    We now complete the first outer layer containing $q$ and then grow the filled box to $[n]^d$ by adding further outer coordinate layers. Consider a layer added in coordinate $i$ to a filled box whose side lengths are all at least $a$. For each new point $x$, choose the $a$ closest old coordinate values along coordinate $i$. In each other coordinate choose a consecutive block of $a$ old values containing the corresponding coordinate of $x$. Each block exists because that side of the box has length at least $a$.
    
    The Cartesian product gives $a^d=t$ distinct vertices in the previously filled box. Their differences from $x$ are at most $a$ in coordinate $i$ and $a-1$ in all other coordinates. Thus all are neighbors of $x$ in $G_M$. In the first layer, insert $q$ before the remaining points; for each remaining point the preceding filled box $[a]^d$ already supplies the $t$ required neighbors. For every later layer the same construction uses the box filled before that layer began. Lemma~\ref{lem:complete-extension} then preserves generic $t$-rigidity at each insertion, proving the claim.
\end{proof}

The next construction starts with a slightly larger clique and uses a different number of neighbors. It covers the range $\sqrt d\,a\le M<\rho_{a+1}$, where the hypothesis of Lemma~\ref{lem:rho-box} with width $a+1$ does not hold.

\begin{lemma}\label{lem:complementary-box}
    Let $a$ be an integer with $1\le a<n$. If $M\ge\sqrt d\,a$, then $G_M$ is generically $t$-rigid for
    \begin{equation*}
      t=a(a+1)^{d-1}.
    \end{equation*}
\end{lemma}

\begin{proof}
    The cube $[a+1]^d$ is a clique: every coordinate difference between its points is at most $a$, so each distance is at most $\sqrt d\,a$. It has $(a+1)^d\ge t+1$ vertices, and therefore its generic $t$-rigidity follows from~\eqref{eq:complete-rank}.
    
    Grow this box one outer coordinate layer at a time. In the growing direction take the $a$ nearest old values, and in each other direction take $a+1$ consecutive old values including the coordinate of the new point. The product gives $a(a+1)^{d-1}$ old neighbors, each within $a$ in every coordinate. Their distances are at most $\sqrt d\,a$. Applying Lemma~\ref{lem:complete-extension} at each insertion completes the proof.
\end{proof}

\section{Proof and sharpness of the constant}\label{sec:sharp}

We now choose the rigidity dimension supplied by the two box constructions. The final argument with opposite corners will show that the resulting constant is optimal.

\begin{proof}[Proof of Theorem~\ref{thm:main}: existence]
    If $n=1$, then $N=1$ and $\E_N$ is empty. The diameter of $[n]^d$ is $\sqrt d\,(n-1)$. Thus, if $M\ge\sqrt d\,(n-1)$, we have $\D_M(\sigma)=\E_N$, and the identity map on $\R_{(M/\sqrt d)^d}$ proves~\eqref{eq:main}. If $M<\sqrt d$, then $(M/\sqrt d)^d<1$. Since every pair $(i,j)\in\E_N$ has $j-i\ge1$, the source family is empty. When $n=2$, the diameter is $\sqrt d$, so these cases cover every value of $M$.
    
    Suppose first that $d=1$. Put $t=\lfloor M\rfloor$. In the remaining range, $1\le t<n-1$. The first $t+1$ consecutive grid points form a clique in $G_M$, because their pairwise distances are at most $t\le M$. Each later point is within distance $t$ of its preceding $t$ grid points. Starting with this clique and adding the remaining points in order, Lemma~\ref{lem:complete-extension} therefore gives a generically $t$-rigid spanning graph. By Theorem~\ref{thm:rigid-transport}, $\R_t\preceq\D_M(\sigma)$. Since $\R_M=\R_{\lfloor M\rfloor} =\R_t$, this is~\eqref{eq:main}.
    
    Now let $d\ge2$ and $\sqrt d\le M<\sqrt d\,(n-1)$. Define
    \begin{equation}\label{eq:a-q}
          a=\left\lfloor\frac{M}{\sqrt d}\right\rfloor,
          \qquad
          q=\left\lfloor\left(\frac{M}{\sqrt d}\right)^d\right\rfloor.
    \end{equation}
    The bounds on $M$ give $1\le a\le n-2$ and $M<\sqrt d\,(a+1)$. We will find an integer $t\ge q$ for which $G_M$ is generically $t$-rigid. Both values of $t$ constructed below are at most $(a+1)^d<n^d=N$, so Theorem~\ref{thm:rigid-transport} applies. It gives $\R_t\preceq\D_M(\sigma)$; restricting this injection to $\R_q\subseteq\R_t$ proves~\eqref{eq:main}.
    
    \emph{Case 1: $M\ge\rho_{a+1}$.} Since $a+1<n$, Lemma~\ref{lem:rho-box} shows that $G_M$ is generically $t$-rigid for $t=(a+1)^d$. Moreover, $M<\sqrt d\,(a+1)$ gives
    \begin{equation*}
        \left(\frac{M}{\sqrt d}\right)^d<(a+1)^d.
    \end{equation*}
    Because $t$ is an integer, the definition of $q$ yields $q\le t-1<t$.
    
    \emph{Case 2: $M<\rho_{a+1}$.} By the definition of $a$, we have $M\ge\sqrt d\,a$. Lemma~\ref{lem:complementary-box} therefore makes $G_M$ generically $t$-rigid for
    \begin{equation*}
        t=a(a+1)^{d-1}.
    \end{equation*}
    It remains to show that $q\le t$.

    When $d=2$, we have $\rho_{a+1}^2=(a+1)^2+a^2$. Hence
    \begin{equation*}
        \frac{M^2}{2}<\frac{\rho_{a+1}^2}{2}
        =a^2+a+\frac12.
    \end{equation*}
    Since $a^2+a$ is an integer, this implies $q=\lfloor M^2/2\rfloor\le a^2+a=t$.
    
    When $d\ge3$, we will show that
    \begin{equation*}
        \left(\frac{\rho_{a+1}}{\sqrt d}\right)^d
        \le a(a+1)^{d-1}.
    \end{equation*}
    Since $M<\rho_{a+1}$, this bound implies $q\le t$. To prove it, put $r=(a+1)/a$, so that $1<r\le2$. It suffices to show
    \begin{equation}\label{eq:elementary}
        \frac{r^2+d-1}{d}\le r^{2(d-1)/d}.
    \end{equation}
    To verify this, set $g(r)=d r^{2(d-1)/d}-r^2-(d-1)$. Then $g(1)=0$ and
    \begin{equation*}
        g'(r)=2r^{(d-2)/d}\bigl((d-1)-r^{2/d}\bigr)\ge0
        \qquad(1\le r\le2),
    \end{equation*}
    because $r^{2/d}\le2^{2/d}<2\le d-1$. Thus $g(r)\ge0$, proving~\eqref{eq:elementary}.

    The definition of $\rho_{a+1}$ gives
    \begin{equation*}
        \frac{\rho_{a+1}^2}{d}
        =a^2\frac{r^2+d-1}{d}.
    \end{equation*}
    Applying~\eqref{eq:elementary} and raising both sides to the power $d/2$, we obtain
    \begin{equation}\label{eq:radius-to-t}
        \left(\frac{\rho_{a+1}}{\sqrt d}\right)^d
        \le a^d r^{d-1}
        =a(a+1)^{d-1}=t.
    \end{equation}
    Since $M<\rho_{a+1}$, it follows that $(M/\sqrt d)^d<t$, and therefore $q\le t$. Both cases give~\eqref{eq:main}.
\end{proof}

\begin{proof}[Proof of Theorem~\ref{thm:main}: optimality]
    Place opposite corners of the grid at positions $1$ and $N=n^d$. Let $M_n=\lceil\sqrt d\,(n-1)\rceil-1$, the largest integer strictly below their distance. For all sufficiently large $n$, $0<M_n\le n^d$. The only interval containing $[1,N]$ is $[1,N]$ itself, and its endpoints are too far apart to form an edge of $G_{M_n}$. Any admissible denominator $c$ must therefore keep $[1,N]$ out of the source family. Its gap is $n^d-1$, so
    \[
    c>\frac{M_n^d}{n^d-1}.
    \]
    Since $M_n/(n-1)\to\sqrt d$, the right-hand side tends to $d^{d/2}$. This gives the required lower bound under the radius restriction in Garsia's original statement.
\end{proof}

\subsection{A weighted rearrangement inequality}
Let $w:\mathcal{E}_N\to[0,\infty)$ be nondecreasing under interval containment. Write $s=(M/\sqrt d)^d$. The matching $f$ from Theorem~\ref{thm:main} gives the rearrangement inequality
\[
   \sum_{e\in\mathcal{R}_s} w(e)
   \le \sum_{e\in f(\mathcal{R}_s)} w(e)
   \le \sum_{e\in\mathcal{D}_M(\sigma)} w(e).
\]
The first inequality uses containment and injectivity. The second uses nonnegativity. For $\lambda_1\ge\cdots\ge\lambda_N$ and an even $\Phi:\mathbb{R}\to[0,\infty)$ nondecreasing on $[0,\infty)$, the weight $w(i,j)=\Phi(\lambda_i-\lambda_j)$ has this property, since for $k\le i<j\le\ell$ we have $0\le\lambda_i-\lambda_j\le\lambda_k-\lambda_\ell$. This is the class of weights considered by Garsia~\cite[Section~2]{Garsia1978}.

Even within this class the denominator is sharp. In the opposite-corner ordering, take $(\lambda_1,\ldots,\lambda_N)=(1,0,\ldots,0,-1)$ and $\Phi(u)=\max\{|u|-1,0\}$. Only $(1,N)$ has positive weight. For any $0<c<d^{d/2}$ and all sufficiently large $n$, this pair belongs to $\mathcal{R}_{M_n^d/c}$ and is absent from $\mathcal{D}_{M_n}(\sigma)$. The two outer sums with this proposed gap bound are $1$ and $0$.

\vskip0.5cm
\noindent \textit{Acknowledgements}.
The authors acknowledge the use of ChatGPT for exploration of proof strategies and assistance with developing and checking arguments. The authors revised the mathematical content and take full responsibility for the final text.

\bibliographystyle{amsplain}
\begingroup
    \raggedright
    \bibliography{references}
\endgroup
\end{document}